\documentclass[12pt]{amsart}

\usepackage{amsmath,amsthm,amsfonts,amssymb}
\usepackage{geometry}
\usepackage{hyperref}
\usepackage{mathtools}

\newcommand{\Z}{\mathbb{Z}}
\newcommand{\fG}{{\mathfrak G}}

\newtheorem{theorem}{Theorem}[section]
\newtheorem{proposition}[theorem]{Proposition}
\newtheorem{corollary}[theorem]{Corollary}
\newtheorem{lemma}[theorem]{Lemma}
\newtheorem{remark}[theorem]{Remark}

\begin{document}
\begin{sloppypar}

\title{Measure Expansivity for Automorphisms of Locally Compact Groups}

\author{C.R.E.~Raja \and S.~Yadav}

\address{Stat-Math Unit, Indian Statistical Institute, Bangalore Centre,
8th Mile Mysore Road, Bangalore 560\,059, India}

\email{creraja@isibang.ac.in \and sush0444@gmail.com}



%=======================================================
%  ABSTRACT
%=======================================================

\begin{abstract}

We study measure expansivity for automorphisms of locally compact groups.
Given an automorphism $\alpha$ of a locally compact group $G$ and a
regular Borel probability measure $\nu$, we say that $\alpha$ is $\nu$-expansive
if there is a neighborhood $U$ of the identity such that $\nu(\bigcap_{n \in \mathbb{Z}} \alpha^n(U) \cdot x) = 0$ for every
$x \in G$.  We first establish several fundamental properties and in particular, show that 
$\nu$-expansiveness is preserved under extensions but not necessarily under factors. 
We also show that, for groups admitting arbitrarily small $\alpha$-invariant neighborhoods, the left and right versions of measure expansivity coincide.  We establish that the Levi subgroup
$M_\alpha = \{x \in G \mid \overline{\{\alpha^n(x)\}} \text{ is compact}\}$
plays a central role in the characterization $E(\alpha)$: under mild conditions, $\nu_s(M_\alpha) = 0$ is equivalent to $\nu$-expansiveness.  For Haar absolutely continuous measure $\nu$, we show that $\nu$-expansiveness is equivalent to non-equicontinuity of $\alpha$, and also to asymptotic $\nu$-expansiveness whenever some orbit accumulates at a point of the support of $\nu$.  We prove that an automorphism $\alpha$ of a locally
compact group is expansive if and only if it is countably expansive and
if and only if $E(\alpha)$ contains every nonatomic measure.  For distal automorphisms of
compact abelian groups satisfying the descending chain condition, we show that 
$\nu$-expansiveness is equivalent to $\nu_s(P_\alpha) = 0$.  For compact
groups, we prove that ergodicity with respect to $\nu_s = \nu * \check\nu$ implies
$\nu$-expansiveness; in particular, if $\alpha$ is weakly mixing with respect to a nonatomic measure $\nu$, then $\alpha$ is $\nu$-expansive.
\end{abstract}

\maketitle

%=======================================================
%  SECTION 1 — INTRODUCTION
%=======================================================

\section{Introduction}

We consider a dynamical system $(X, \alpha)$, where $X$ is a metric space and $\alpha\colon X\to X$ is a homeomorphism.  For $x\in X$ and $\delta >0$, the Bowen ball of radius $\delta$ around any point $x$ is denoted by $\Gamma _\delta (x)$ and is defined by $\Gamma _\delta (x) = \{y \in X \mid d(\alpha ^n(x), \alpha ^n(y)) < \delta  {~~\rm for ~~all ~~} n \in \Z \} $.  Bowen balls play a fundamental role in the study of dynamical systems, particularly in the investigation of entropy and the long-term behavior of orbits.  A homeomorphism $\alpha\colon X\to X$ is called expansive on $X$ if there exists a $\delta >0$ such that for every $x\in X$ the Bowen ball $\Gamma _\delta (x)$ is a singleton.  Expansive homeomorphisms have been extensively studied; see, for instance, \cite{Ut}, \cite{Man79}, \cite{Lew89}, \cite{JaUt} and the references therein. \\

Arbieto and Morales~\cite{Mor2013} introduced a measure-theoretic generalization of expansivity, in which the separation of orbits is considered with respect to Borel probability measures.  
More precisely, a homeomorphism $\alpha \colon X \to X$ is called $\mu$-expansive (or $\mu$ is called expansive measure for $\alpha$) for a Borel probability measure $\mu$ on $X$ if there is a $\delta >0$ such that $\mu(\Gamma_\delta(x)) = 0$ for every $x \in X$.  Thus, unlike the classical notion of expansivity, which requires every Bowen ball to consist of a single point, measure expansivity only requires these sets to be null with respect to the given measure $\mu$. Every expansive homeomorphism is $\mu$-expansive for every nonatomic Borel probability measure $\mu$. However, in general, the converse is not true.\\
 
Measure expansiveness relaxes point-wise topological requirements by using a Borel probability measure, allowing one to study chaos in a statistical or measure-theoretic framework (see \cite{Mor2025}).  
The existence and properties of expansive measures have subsequently attracted considerable attention. Morales proved that no homeomorphism of a compact interval admits an expansive measure and characterized the $\mu$-expansive homeomorphisms of the circle as precisely the Denjoy homeomorphisms~\cite{Mor2025}. In 2016, Morales investigated the supports of expansive measures and established more connections between expansivity and the support of such measures~\cite{Mor16}. The author subsequently established a characterization of homeomorphisms admitting expansive measures in terms of the existence of sufficiently many invariant supports. Further developments were obtained in 2018 by Lee, Morales and Shin~\cite{LeMoSh}, who studied the Borel complexity of the space of expansive measures. In 2019, Das and his coauthor extended the notion of measure expansivity to the setting of uniform spaces~\cite{DD19}.\\

Many of the classic examples of expansive homeomorphisms, such as
hyperbolic automorphisms of the torus and the shift on
$(\mathbb{Z}/2\mathbb{Z})^{\mathbb{Z}}$, are automorphisms of compact
groups. This leads us to look at expansivity for automorphisms of locally
compact groups. Consider an algebraic dynamical system $(G, \alpha)$
consisting of a locally compact group $G$ and an automorphism $\alpha$ of
$G$. We say $\alpha$ is \emph{expansive} if there
is a neighborhood $U$ of $e$ such that
$\bigcap_{n \in \mathbb{Z}} \alpha^n(U) = \{e\}$. 
Expansive automorphisms of locally compact groups have been studied extensively. For instance, Lam~\cite{Lam70} and
Lawton~\cite{Law73} showed that a compact connected group admitting an
expansive automorphism is abelian and finite dimensional.  Kitchens and
Schmidt~\cite{Kit87, KiSc89, Sch90, Sch95} gave a complete characterization in terms of the descending chain condition and solenoidal systems. On non-compact groups, Eisenberg~\cite{Eis66}, Aoki~\cite{Aok79},
and Bhattacharya~\cite{Bha04} studied the Lie group setting, and Shah~\cite{Sha20} showed that every connected locally compact group admitting an expansive automorphism is nilpotent.  On totally disconnected locally compact groups, the scale theory of Willis~\cite{Wa, W}, the
work of Baumgartner--Willis~\cite{BaWi04} and Gl\"ockner--Raja~\cite{GlRa17}
provide a detailed structural picture.\\

In this paper, we investigate expansive measures for automorphisms of locally compact groups. The underlying group structure gives rise to features that are absent in the purely metric setting.  Let $(G,\alpha)$ be an algebraic dynamical system and $M^1(G)$ be the space of all regular Borel probability measures on $G$. We equip $M^1(G)$ with the weak$^*$-topology, that is, the smallest topology for which the functions $\mu \mapsto \int f \, d\mu$ are continuous for all bounded continuous functions $f$ on $G$. For $\mu , \nu \in M^1(G)$, the convolution $\mu * \nu$ of $\mu$ and $\nu$ is defined by $\mu *\nu  (E) = \int \nu (x^{-1}E) d\mu (x)$ for any Borel set $E$ in $G$.  For a measure $\nu \in M^1(G)$ consider the following:

\begin{enumerate}

\item adjoint of $\nu$, $\check \nu$ defined by $\check \nu (E) = \nu (E^{-1})$ for any Borel set $E$ in $G$;

\item the symmetrization of $\nu$, $\nu _s = \nu *\check \nu$; 

\item $\nu ^2 =\nu *\nu$. 

\end{enumerate}

The translations of $\bigcap_{n \in \mathbb{Z}} \alpha^n(U)$ can be taken on the left or on
the right; there are two natural ways to define measure expansivity.  For a $\nu \in M^1(G)$, we say $\alpha$ is \emph{left $\nu$-expansive} if there is a neighborhood $U$ of the
identity $e$ such that $\nu\!\bigl(x \cdot \bigcap_{n \in \mathbb{Z}} \alpha^n(U)\bigr) = 0$
for all $x \in G$, and \emph{right $\nu$-expansive} if there is a neighborhood $U$ of $e$ such that
$\nu\!\bigl(\bigcap_{n \in \mathbb{Z}} \alpha^n(U) \cdot x\bigr) = 0$
for all $x \in G$.  Let   $E_l(\alpha) = \{\nu \in M^1(G) : \alpha \text{ is left } \nu\text{-expansive}\},
  \quad
  E_r(\alpha) = \{\nu \in M^1(G) : \alpha \text{ is right } \nu\text{-expansive}\}.$
However, we show that these two sets of measures coincide in some cases (Proposition \ref{sin}). Furthermore, using the map $\nu \mapsto \check \nu$, one may establish a bijection between $E_l(\alpha ) $ and $E_r (\alpha )$.  In view of this one-to-one correspondence between $E_l(\alpha )$ and $E_r(\alpha )$, we say that an automorphism $\alpha \in {\rm Aut}(G)$ is $\nu$-expansive for a measure $\nu$ if there is a neighborhood $U$ of $e$ in $G$, $\nu (\cap \alpha ^n (U) x)=0$ for all $x\in G$.  Let $E(\alpha)= E_r(\alpha )$.\\

The main theme of this paper is the interplay between measure expansivity and the structure of the underlying group/dynamical system. In particular, we study how the group structure shapes measure expansivity. The subgroup of all elements of $G$ whose $\alpha$-orbit has compact closure (Levi subgroup of $\alpha$) turns out to govern which measures lie in $E(\alpha )$ (see Proposition \ref{nec}). For measures absolutely continuous with respect to the Haar measure, $\nu$-expansivity is equivalent to the failure of equicontinuity (see Theorem \ref{Haar}).  These results lead to our main theorem, which shows that for an automorphism $\alpha$ of a locally compact group, expansivity, measure expansivity and countable expansivity are all equivalent (see Theorem \ref{mexp}); this improves Theorem 2.1 of \cite{AC} for automorphisms of locally compact groups.  This is in sharp contrast to the metric setting, where $\mu$-expansive homeomorphisms need not be expansive.  Finally, on compact abelian groups we characterize $\nu$-expansivity of distal automorphisms in terms of the sets of periodic points (see Theorem \ref{ad}). We establish that ergodicity with respect to $\nu _s$ is sufficient for $\nu$-expansivity, while ergodicity with respect to $\nu$ is not (see Theorem \ref{serg}).\\

The paper is organized as follows.  In Section 2, we record basic properties of
$\nu$-expansivity and of the set $E(\alpha )$, including its behavior under extensions
and under convolution, and the role of the Levi subgroup.  In Section 3, we characterize
$\nu$-expansivity for measures absolutely continuous with respect to the Haar measure.
In Section 4, we use Cantor--Bendixson ranks to show that the notions of countable expansivity and expansivity coincide for automorphisms of locally compact groups.  In Section 5, we study
automorphisms of compact abelian groups, where the descending chain condition, distality
and ergodicity are related to $\nu$-expansivity.\\

\begin{section}{Fundamental properties}

Given two dynamical systems $(X, \alpha)$ and $(Y, \beta )$.  We say that $(Y, \beta)$ is a factor of $(X, \alpha)$ or $(X, \alpha)$ is an extension of $(Y, \beta)$ if there is a continuous surjective map $\pi \colon X \to Y$ such that $\pi (\alpha (x)) = \beta \pi (x)$ for all $x\in X$.  We now show that the measure expansivity is preserved under extensions, which is not the case for expansivity.  If $\phi \colon X \to Y$ is a measurable map, then for any measure $\mu$ on $X$, the push-forward $\phi _* \mu $ of $\mu$, defined by $\phi _*\mu (E) = \mu (\phi ^{-1}(E))$ for any Borel subset $E$ of $Y$, is a probability measure on $Y$.  

\begin{proposition}\label{q}
Let $(X, \alpha)$ be an extension of $(Y, \beta)$.  Let $\nu$ be a measure on $X$ and  
$\pi : X \to Y$ be a uniformly continuous surjective map 
such that $\pi \circ \alpha = \beta \circ \pi$.
If $\beta$ is $\pi_*\nu $-expansive, then $\alpha$ is 
$\nu$-expansive.
\end{proposition}

\begin{proof}
Since $\beta$ is $\pi _* \nu $-expansive, there exists $\epsilon >0$ such that for any $y \in Y$, $\pi _* \nu(V_y) = 0$ where $V _y = \{ z \in Y \mid d(\beta ^n(z), \beta ^n (y)) <\epsilon {\rm ~~for~~ all}~~n \in \mathbb{Z} \}$. Since $\pi$ is uniformly continuous, there is a $\delta >0$ such that $d(\pi (x_1), \pi (x_2)) < \epsilon $ whenever $d(x_1, x_2) < \delta $. For any $x\in X$, let $U _x = \{ z \in X \mid d(\alpha ^n(z), \alpha ^n (x)) <\delta {\rm ~~for~~ all}~~n \in \mathbb{Z} \}$.  Then $\pi (U_x) \subset V_{\pi (x)}$.  
Consequently, $\nu (U _x) \le \nu \big(\pi^{-1}(V _{\pi (x)} ) \big)=\pi _* \nu(V _{\pi (x)})=0$.  This shows that $\alpha$ is $\nu$-expansive.
\end{proof}

\begin{remark}
We say that $(Y,\beta)$ is a \emph{split factor} of $(X,\alpha)$ if $X=Y\times Z$ and $\alpha=\beta\times\gamma$ for some homeomorphism $\gamma$ of $Z$. It is known that expansivity is preserved under split factors, but measure expansivity is not preserved under split factors.  Easy example can be given using Proposition \ref{q}: take $X= \mathbb{T}^2 \times C$ and 
$\alpha = T\times I$ where $T$ is a expansive automorphism on the $2$-dimensional torus $\mathbb{T}^2$ and $I$ is the identity map on any non-trivial compact set $C$.  Since $\mathbb{T}^2$ along with $T$ is a quotient of $X$ and $\alpha$, $\alpha$ is measure expansive for any non-atomic non-zero product measure $\nu _1 \times \nu _2$ on $X$.  Now $(C, I)$ is a factor of $(X, \alpha)$, but $(C, I)$ is not measure expansive for any non-zero measure.   
\end{remark}

It may be noted that the expansivity of $(X, \alpha)$ implies that $\alpha$ is not equicontinuous on any subset other than fixed points.  We now also prove a similar result for the $\nu$-expansivity.  

\begin{proposition}\label{es}
Suppose $\alpha$ is $\nu$-expansive and $Y\subset X$ that is $\alpha$-invariant.  If $\alpha \colon Y \to Y $ is equicontinuous, then $\nu (Y)=0$.  
\end{proposition}

\begin{proof}
Let $\epsilon >0$ be such that $\nu (\{ y \mid d(\alpha ^n(x), \alpha ^n(y) )<\epsilon {~~\rm for ~~all}~~n \in \Z \} )=0$ for all $x\in X$.  Since $\alpha\colon Y \to Y$ is equicontinuous, there is a $\delta >0$ such that $d(x,y) < \delta $ implies $d(\alpha ^n(x), \alpha ^n(y) )<\epsilon$ for all $n$ and all $x,y \in Y$.  This implies that $\nu (\{ y \in Y \mid d(\alpha ^n(x), \alpha ^n(y) )<\delta \})=0$ for all $x\in Y$.  Thus, $\nu (Y) =0$.
\end{proof}

We now look at the locally compact groups and their automorphisms.  We first prove that for groups having small invariant neighborhoods of $e$ (e.g., abelian groups and compact groups have small invariant neighborhoods of $e$), $E_l(\alpha ) = E_r(\alpha )$. Recall that in general we only have a one-to-one correspondence between measures in $E_l(\alpha ) $ and $E_r(\alpha )$.  

\begin{proposition}\label{sin}
Let $G$ be a locally compact group having small invariant neighborhoods of $e$.  Then for any automorphism $\alpha$, $E_l(\alpha ) = E_r(\alpha)$.     
\end{proposition}

\begin{proof}
Let $\nu \in E_l(\alpha ) $.  Then there is a neighborhood $U$ of $e$ such that $\nu (x\cap \alpha ^n (U)) =0$ for all $x\in G$.  Let $V$ be an invariant neighborhood of $e$ contained in $U$.  
Then $x \cap \alpha ^n (V) = \cap \alpha ^n (V) x$ for any $x\in G$.  This implies that $\nu (\cap \alpha ^n (V)x) =0$ for all $x\in G$.  Thus, $\nu \in E_r(\alpha )$.   Similarly, we may show that 
$E_r(\alpha ) \subset E_l(\alpha )$.  
\end{proof}

For any automorphism $\alpha$ of a locally compact group $G$, let $M_\alpha = \{ x\in G \mid \overline {\{ \alpha ^n (x) \}} ~~{\rm is ~~ compact}\} $.  Then $M_\alpha$ is a closed subgroup of $G$ and is known as the Levi subgroup of $\alpha$ (for a totally disconnected locally compact group $G$, see Proposition 3 of \cite{W}). We now show the crucial role played by the Levi subgroup $M_\alpha$ in determining the measures in $E(\alpha )$.  

A compact group $K$ is called strongly complete if $K$ is a totally disconnected locally compact (tdlc) group and its finite-index subgroups are open.  Any topologically finitely generated profinite group is strongly complete (see \cite{NiSe}) for instance, the group of $p$-adic integers is strongly complete.

\begin{lemma}\label{sceq}
Let $G$ be a locally compact group and $\alpha$ be an automorphism such that $G=M_\alpha$. Suppose compact subgroups of $G$ are strongly complete.  Then 

\begin{enumerate}
    \item[(i)] any $\alpha$-invariant tdlc subgroup of $G$ has arbitrarily small compact open $\alpha$-invariant subgroups and compact subgroups of $G/G^0$ are strongly complete where $G^0$ is the connected component $e$ in $G$; 
    \item[(ii)] $\alpha$ is equicontinuous.      

\end{enumerate}
\end{lemma}

\begin{proof} 
(i) Let $X$ be a $\alpha$-invariant tdlc subgroup of $G$.  Then $X$ has arbitrarily small compact open subgroups.  Let $K$ be a compact open subgroup of $X$.  By \cite{Wa}, there is a $\alpha$-invariant compact set $C$ contained in $X$ such that $K\subset C$.  Since $K$ is open, there are finitely many points $x_1, x_2, \cdots , x_n$ in $C$ such that $C\subset \cup _i Kx_i$. This implies that $|K/K\cap \alpha ^i (K)| \leq n$ for all $i$. Since $K$ is strongly complete, by Theorem 2.4 of \cite{Pe}, $\{ K\cap \alpha ^i (K) \mid i \in \Z  \}$ is a finite collection.  Therefore, $\cap \alpha ^i (K)$ is a finite intersection, hence $\cap \alpha ^i (K)$ is open.  Thus, every compact open subgroup of $X$ contains an $\alpha$-invariant compact open subgroup.  

Let $K$ be a compact subgroup of $G/G^0$ and $A$ be a subgroup of $K$ of finite index.  Then there is a closed subgroup $H$ of $G$ and a subgroup $B$ of $H$ such that $G^0\subset B\subset H$ and $H/G^0 =K$ and $B/G^0 =A$.  This implies that $H$ is almost connected and hence $H$ contains a compact normal subgroup $L$ such that $H/L$ is a real Lie group.  This implies that $G^0L$ is an open subgroup of $H$ of finite index.  Since $[H : B] <\infty$, we get that $L\cap B$ is a subgroup of finite index in $L$.  Since $L$ is strongly complete, $L\cap B$ is open in $L$.  Since $G^0L/G^0\simeq L/L\cap G^0$ and $L\cap G^0\subset L\cap B$, we get that $G^0(L\cap B)$ is open in $G^0L$.  Since $G^0L$ is open in $H$, $G^o(L\cap B)$ is open in $H$.  Since 
$G^0(L\cap B) \subset B$, $B$ is open in $H$.  Thus, $K$ is strongly complete.

To prove (ii).  We first consider the case when $G$ is a connected real Lie group and prove that $\alpha$ generates a compact group of automorphisms of $G$.  Suppose $G$ is a connected real Lie group with Lie algebra $\fG$.  Since compact subgroups of $G$ are strongly complete, $G$ has no infinite compact subgroups.  Then the contraction subgroups $C(\alpha ^{\pm 1}) = \{x \in G \mid \lim _{n \to \infty } \alpha ^{\pm n} (g) = e \}$ are closed subgroups but since $M_\alpha = G$, $C(\alpha ^{\pm 1}) = \{ e \}$.  This shows that eigenvalues of $d\alpha$ are of absolute value one.  Since $G$ has no compact subgroups, Aut$(G)$ is an almost algebraic subgroup of $GL(\fG )$ (See \cite{Da92}).  Thus, replacing $\alpha$ by a power of $\alpha$, we get that $\alpha = tu=ut$ where $u$ is a unipotent automorphism of $G$ and $t$ generates a compact group of automorphisms of $G$.  Since $M_\alpha =G$, we get that $M_u =G$.  Since $u$ is unipotent, $u$ is trivial.  Therefore, $\alpha$ generates a compact group of automorphisms of $G$.  

Let $G$ be any locally compact group.  
Let $G^0$ be the connected component of $e$ in $G$ and $U$ be a compact neighborhood of $e$ in $G$. Considering the compact neighborhood $UG^0/G^0$ in $G/G^0$, which is a tdlc group, by (i) there is a subgroup $N$ of $G$ containing $G^0$ such that $N/G^0$ is a compact open $\alpha$-invariant subgroup contained in $UG^0/G^0$.  Then $N$ is an open $\alpha$-invariant almost connected subgroup of $G$.  Then $N$ contains a $\alpha$-invariant compact normal subgroup $L$ such that $N/L$ is a real Lie group.  By assumption, $L$ is strongly complete; hence by (i) $L$ contains small compact open normal subgroups invariant under $\alpha$.  Thus, $U\cap N$ contains a $\alpha$-invariant compact normal subgroup $L_U$ such that $N/L_U$ is a real Lie group.  Therefore, the factor automorphism of $\alpha$ on $N/L_U$ is equicontinuous.  Thus, every compact neighborhood $U$ of $e$ contains a $\alpha$-invariant compact normal subgroup $L_U$ and an $\alpha$-invariant open subgroup $N$ containing $L_U$ such that $N\subset UG^0 $ and the factor automorphism of $\alpha$ on $N/L_U$ is equicontinuous.  Therefore, $\alpha$ is equicontinuous.\end{proof}

The next result, Proposition \ref{nec} emphasizes the importance of the condition that all orbits have compact closure, particularly the importance of compact groups.  

\begin{proposition}\label{nec}
Let $G$ be a locally compact group and $\alpha$ be an automorphism of $G$.  If $\nu _s( M_\alpha ) =0$, then $\alpha$ is $\nu$-expansive. Further, if compact subgroups of $G$ are strongly complete, then the converse also holds.

In particular, if $G$ is a unipotent algebraic group over real or $p$-adic field, then 
$\alpha$ is $\nu$-expansive if and only if $\nu _s(M_\alpha )=0$.

\end{proposition}

\begin{proof}
If $\nu _s (M_\alpha ) =0$, then $\nu (M_\alpha x)=0$ for $\nu$-almost every $x$.  Let $U$ be a relatively compact neighborhood of $e$ in $G$.  Then $g\in \cap \alpha ^n (U) $ implies $\{ \alpha ^n(g) \mid n \in \Z \}\subset U$, hence $g\in M_\alpha$.  This implies that $\cap \alpha ^n(U) x \subset M_\alpha x$ for any $x\in G$.  Therefore, $\nu (\cap \alpha ^n (U)x) =0$ for $\nu$-almost every $x$.  Thus, $\alpha$ is $\nu$-expansive. 

Further, assume that compact subgroups of $G$ are strongly complete.  By Lemma \ref{sceq}, $\alpha$ is equicontinuous on $M_\alpha$.  If $\alpha$ is $\nu$-expansive, by Proposition \ref{es}, $\nu (M_\alpha)=0$ and hence $\nu _s(M_\alpha )=0$.
\end{proof}

Next, we explore some basic properties of $E(\alpha )$ in the convolution semigroup $M^1(G)$.  

\begin{proposition}\label{con}

\begin{enumerate}
    \item $E(\alpha )$ is closed under convolution on the right by any measure, that is, 
    $E(\alpha ) *\nu \subset E(\alpha)$ for any measure $\nu \in M^1(G)$.

    \item $E(\alpha)$ is stable under passage to absolutely continuous measures, that is, $\mu \in E(\alpha )$ whenever $\mu \in M^1(G)$ is absolutely continuous with respect to a measure $\nu \in E(\alpha )$.
\end{enumerate}

 \end{proposition}

\begin{proof}
(1). If $\nu _1 \in E(\alpha )$ and $\nu _2 \in M^1(G)$, then choose a small neighborhood $U$ of $e$ such that $\nu _1 (\cap \alpha ^n (U) x)=0$ for all $x\in G$.  Then $\nu _1 *\nu _2 ( \cap \alpha ^n (U) x ) = \int \nu _1 (\cap \alpha ^n (U)x y^{-1} ) d\nu _2 (y) =0$.  
This proves that $E(\alpha )$ is closed under convolution on the right by any measure.  

(2). If $\mu \ll \nu$ for some $\nu \in E(\alpha )$, then there is a neighborhood $U$ of $e$ such that $\nu (\cap \alpha ^n (U) x)=0$ for all $x\in G$.  Since $\mu \ll \nu$, $\mu (\cap \alpha ^n (U) x)=0$ for all $x\in G$.  Thus, $\mu \in E(\alpha )$.
\end{proof}

\begin{remark}
$E(\alpha)$ need not be closed under convolution on the left.

Let $G = \mathbb{R}\rtimes\mathbb{R}_+^*$ be the affine group with multiplication 
$(a_1, b_1)(a_2, b_2) = (a_1 a_2, a_1 b_2 + b_1)$, identity $e = (1, 0)$, and inverse $(a, b)^{-1} = (1/a, -b/a)$. Define $\alpha \in \mathrm{Aut}(G)$ by $\alpha(a, b) = (a, tb)$ for some $t > 1$.

For the neighborhood $U = (1-\epsilon, 1+\epsilon)\times(-\epsilon, \epsilon)$ of $e$, 
$$\Gamma_U := \bigcap_{n\in\mathbb{Z}}\alpha^n(U) = (1-\epsilon, 1+\epsilon)\times\{0\}.$$

Let $\nu_1 = m_{\mathbb{R}_+^*}\otimes\delta_{-1}$, where $m_{\mathbb{R}_+^*}$ is Lebesgue measure. For any $z = (a_0, b_0) \in G$, 
$$\Gamma_U\cdot z = \{(aa_0, ab_0) : a\in(1-\epsilon, 1+\epsilon)\}$$ 
meets the line $b = -1$ in at most one point, so $\nu_1(\Gamma_U\cdot z) = 0$. Thus $\nu_1 \in E(\alpha)$.

Let $\nu_2$ be the pushforward of Lebesgue measure on $[1,2]$ along $s\mapsto(s,s)$; it is non-atomic. For $y = (s,s)$ we have $y^{-1} = (1/s, -1)$, and for $x = (1, 0)$:
$$y^{-1}\Gamma_U\cdot x = \{(a/s, -1) : a\in(1-\epsilon, 1+\epsilon)\},$$ 
a horizontal segment on $b = -1$ with $\nu_1$-mass $2\epsilon/s$. Therefore
$$(\nu_2 * \nu_1)(\Gamma_U\cdot x) = \int_1^2 \frac{2\epsilon}{s}\,ds = 2\epsilon\ln 2 > 0.$$

Since this holds for every $\epsilon > 0$, $\nu_2 * \nu_1 \notin E(\alpha)$.
\end{remark}

\end{section}

\begin{section}{Absolutely continuous measures}

Throughout this section, unless stated otherwise, let $G$ be a locally compact group equipped with a Haar measure $\omega _G$, $\alpha$ be an automorphism of $G$ and let $\nu \in M^1(G)$.  We first examine the relationship among the following statements: 

\begin{enumerate}
\item $\alpha$ is $\nu$-expansive;
\item $\alpha$ is not equicontinuous;
\item $\alpha$ is asymptotically $\nu$-expansive: Formally, $\alpha $ is called asymptotically $\nu$-expansive if there is a compact neighborhood $U$ of $e$ such that $\lim _{|n| \to \infty}\nu (\alpha ^n (\cap _k\alpha ^k(U)x) ) = 0$ for all $x\in G$.
\end{enumerate}
Analyzing the accumulation points of orbits is essential for contrasting equicontinuity with asymptotic $\nu $-expansivity:  Formally, an orbit $\{\alpha ^n(x) \}$ has an accumulation point $y$ if there is a subsequence $k_n$ such that $\lvert k_n \rvert \to  \infty$ and $\alpha ^{k_n} (x) \to y$ as $n \to \infty$.

\begin{theorem}\label{Haar}
Assume that $\nu\in M^1(G)$ is absolutely continuous with respect to the Haar measure $\omega_G$ on $G$. 
Then $(1)$ and $(2)$ are equivalent and $(1)\Rightarrow(3)$.  If, in addition, there is $x_0\in G$ such that 
$\{\alpha^n (x_0) \}$ admits an accumulation point in $\operatorname{supp}\nu$, then $(3)\Rightarrow(2)$, and hence $(1)-(3)$ are equivalent.
\end{theorem}

\begin{proof}
It is easy to see that (1) implies (3).  We now see the rest of the implications.  
 
\noindent\textit{$(1) \Rightarrow (2)$.}
Suppose $\alpha $ is equicontinuous.  Then for any neighborhood $U$ of $e$, $\cap \alpha ^n (U)$ is also a neighborhood of $e$.  For any non-zero measure $\nu$, the support of $\nu$ is not empty.  Let $x$ be in the support of $\nu$.  Since $\cap \alpha ^n (U)$ is a neighborhood of $e$, $\cap \alpha ^n(U)x$ is a neighborhood of $x$, hence $\nu ( \cap \alpha ^n(U)x)>0$.  This implies that $\alpha$ is not $\nu$-expansive.  Thus, $E(\alpha) $ does not contain any probability measure.   This proves that (1) implies (2).  

\noindent\textit{$(2) \Rightarrow (1)$.} Suppose $\alpha$ is not $\nu$-expansive.  Let $U$ be any open neighborhood of $e$ and $V$ be a neighborhood of $e$ such that 
$VV^{-1}\subset U$.  Since $\alpha$ is not $\nu$-expansive, $\nu ((\cap \alpha ^n (V)) a) >0$ for some $a\in G$.  Since $\nu \ll \omega _G$, $\omega _G( (\cap \alpha ^n (V)) a) >0$.  Since right translates of Haar-null sets are Haar-null, $\omega _G (\cap \alpha ^n (V) )>0$.  Let $E= \cap \alpha ^n (V)$.  Then by Steinhaus Lemma, $EE^{-1}$ is a neighborhood of $e$.  Since $E$ is $\alpha$-invariant, $EE^{-1}$ is $\alpha$-invariant.  Since $VV^{-1}\subset U$ and $E\subset V$, we get that $EE^{-1} \subset VV^{-1}\subset U$.  Thus, $\alpha$ is equicontinuous.  This proves that (2) implies (1).

\noindent\textit{$(3)\Rightarrow(2)$.}  Assume that there are $x\in G$ and $z\in\operatorname{supp}\nu$ such that $z$ is an accumulation point of $\{\alpha^n(x)\}$. Assume that $\alpha$ is equicontinuous and let $U$ be a compact neighborhood of $e$. Choose a neighborhood $V$ of $e$ with $\alpha^n(V)\subset U$ for all $n\in\mathbb{Z}$; then $V\subset\Gamma_U$. Choose a symmetric neighborhood $W$ of $e$ with $W^2\subset V$. Since $z\in\operatorname{supp}\nu$ and $Wz$ is a neighborhood of $z$, we have $c=\nu(Wz)>0$, and $\alpha^n(x)\in Wz$ for infinitely many $n$. For each such $n$, $z\in W\alpha^n(x)$ as $W=W^{-1}$, and hence
\[
Wz\subset W^2\alpha^n(x)\subset V\alpha^n(x)\subset\Gamma_U\,\alpha^n(x)=\alpha^n(\Gamma_U x).
\]
Thus $\nu(\alpha^n(\Gamma_U x))\ge c>0$ for infinitely many $n$, so $\nu(\alpha^n(\Gamma_U x))\not\to 0$. Since $U$ was arbitrary, $\alpha$ is not asymptotically $\nu$-expansive.
\end{proof}

\begin{remark}
It may be noted that local compactness of G alone does not yield $(3)\Rightarrow(2)$. Let $G=\mathbb{R}\times\mathbb{Z}^2$, $\alpha(t,v)=(t,Av)$ with $A=\begin{psmallmatrix}1&1\\0&1\end{psmallmatrix}$, and $\nu=\lambda|_{[0,1]}\otimes\delta_{(0,1)}\ll\omega_G$. Then $\alpha$ is equicontinuous, yet for $U=[-1,1]\times\{0\}$ we have $\nu(\alpha^n(\Gamma_U x))=0$ for all but at most one $n$, since $A^n(k,m)=(k+nm,m)=(0,1)$ for at most one $n$; hence $\alpha$ is asymptotically $\nu$-expansive.
\end{remark}

We now show that the additional condition in Theorem \ref{Haar} for asymptotic $\nu$-expansive is always true in some situations.   

\begin{proposition}\label{eap}
Assume that $\alpha$ is equicontinuous and let $x\in G$.  Then $x$ is itself an accumulation point of $\{\alpha ^n(x) \}$ whenever $\{\alpha ^n(x) \}$ has an accumulation point.     
\end{proposition}

\begin{proof}
Let $U$ be any neighborhood of $e$ in $G$.  Since $\alpha$ is equicontinuous, there is a neighborhood $V$ of $e$ in $G$ such that $\alpha ^n (V) \subset U$ for all $n$.  Let $W$ be a neighborhood of $e$ in $G$ such that $WW\subset V$ and $W^{-1} =W$.  Let $z$ be an accumulation point of $\{\alpha ^n(x) \}$.  Then 
$\alpha ^n (x) \in Wz$ for infinitely many $n$.  For any $N \geq 1$ there are $n _1$ and $n_2$ such that $n _1 - n_2 \geq N$ and $\alpha ^{n_1} (x)\in Wz$ and 
$\alpha ^{n_2} (x)\in Wz$.  Therefore, $\alpha ^{n_1}(x)\alpha ^{n_2}(x^{-1}) \in WW \subset V$.  Thus, for any $N \geq 1$, there is a $m= n_1-n_2 \geq N$ such that $\alpha ^m(x) \in Vx$.  This proves the result.  
\end{proof}

\begin{corollary}
Assume that $\nu$ is absolutely continuous with respect to the Haar measure $\omega _G$ on $G$ and that for some $x_0$ in the support of $\nu$, $\{\alpha ^n(x _0) \}$ has an accumulation point.  Then $(1) - (3)$ are equivalent.  In particular, if $G$ is almost connected compact, that is $G$ has only finitely many connected components, then $(1) - (3)$ are equivalent.
\end{corollary}

\begin{proof} Assume that for some $x_0$ in the support of $\nu$, $\{\alpha ^n(x _0) \}$ has an accumulation point.  Then as in Theorem \ref{Haar}, it is sufficient to show that the equicontinuity of $\alpha$ implies that $\alpha$ is not asymptotically $\nu$-expansive.  Suppose $\alpha$ is equicontinuous.  By Proposition \ref{eap}, $x_0$ is an accumulation point of $\{\alpha ^n(x _0) \}$.  Since $x_0$ is in the support of $\nu$, Theorem \ref{Haar} implies that $\alpha$ is not asymptotically $\nu$-expansive. 

Assume that $G$ is almost connected.  Then Theorem 4.3 of \cite{GrMo} implies that $\{ T^n \mid n \in \Z \}$ is relatively compact in Aut$(G)$ equipped with Braconnier topology.  This implies that the closure of all orbits $\overline {\{\alpha ^n(x) \}}$ is compact.  Thus, $(1) - (3)$ are equivalent for any absolutely continuous measure $\nu \in M^1(G) $. \end{proof}

\begin{corollary}  
Suppose $\nu \in M^1(G)$ is such that the closure of $\{ \alpha ^n (\nu ) \}$ contains a measure which is absolutely continuous with respect to the Haar measure.  Then $\nu \in E(\alpha )$ if and only if $\alpha$ is not equicontinuous.
\end{corollary}

\begin{proof}
Let $\rho$ be an absolutely continuous measure that is in the closure of $\{ \alpha ^n (\nu ) \}$.  
Suppose $\alpha$ is not equicontinuous.  Then by Theorem \ref{Haar}, there is an compact neighborhood $U$ of $e$ such that 
$\rho _s (\Gamma _U) =0$.  Since $\Gamma _U$ is $\alpha$-invariant, $\nu _s(\Gamma _U)= \alpha ^n (\nu _s) (\Gamma _U) $ for all $n$, hence by Portmanteau Theorem $\nu _s(\Gamma _U) \leq \rho _s (\Gamma _U)=0$ (see Theorem 2.1 of \cite{Bi99}). Hence $\nu(\Gamma_U x)=0$ for $\nu$-almost every $x$, and by Lemma~3.1 of \cite{Mor2025}, $\alpha$ is $\nu$-expansive.
\end{proof}

Further applying the basic properties in Proposition \ref{con}, we show the density of expansive measures for automorphisms that are not equicontinuous.

\begin{corollary}\label{dense}
$E(\alpha ) = \emptyset$ or $E(\alpha )$ is dense in $M^1(G)$.
    
\end{corollary}

\begin{proof}
Suppose $E(\alpha ) \not = \emptyset$.  Then by Theorem \ref{Haar}, $\alpha$ is not equicontinuous on $G$.  For any compact neighborhood $U$ of $e$ in $G$, let $\nu _U = \frac{1}{m(U)}1_U m$ where $m$ is the right Haar measure on $G$ and $1_U$ is the indicator function on $U$.  Then $\nu _U$ is absolutely continuous and hence by Theorem \ref{Haar}, $\nu _U \in E(\alpha )$ for any compact neighborhood $U$ of $e$ in $G$.  

Let $(U_n)$ be a decreasing compact neighborhoods of $e$ such that $\cap U_n = \{ e \}$.  Then $\nu _{U_n} \in E(\alpha )$.  

Let $\nu \in M^1(G)$.  Then by Proposition \ref{con}, $\nu _{U_n} *\nu \in E(\alpha )$ for all $n$.  Since $\cap U_n = \{ e \}$, we get that $\nu _{U_n} \to \delta _e$, hence $\nu _n *\nu \to \nu$.  This shows that $E(\alpha )$ is dense in $M^1(G)$.
\end{proof}

\end{section}

\begin{section}{Measure Expansive automorphisms}

We say that $\alpha$ is \emph{measure expansive} if $E(\alpha)$ contains every nonatomic probability measure, and \emph{countably expansive} if there is a neighborhood $U$ of $e$ such that $\Gamma_U=\bigcap_{n\in\mathbb{Z}}\alpha^n(U)$ is countable. Clearly, every expansive automorphism is measure expansive. For homeomorphisms of compact metric spaces, Artigue and Carrasco-Olivera \cite{AC} showed that measure expansivity is equivalent to countable expansivity, but neither notion implies expansivity: for instance, the identity map of the countable compact space $\{0\}\cup\{1/n:n\ge 1\}$ is countably expansive, and vacuously measure expansive, but it is not expansive. We observe that this cannot happen for automorphisms of locally compact groups: expansivity, measure expansivity and countable expansivity all coincide. We first recall the relevant notions.\\

For a topological space $A$, let $A'$ denote the set of limit points of $A$, and define the Cantor--Bendixson derivatives by $A^{(0)} = A$, $A^{(\beta +1)} = (A^{(\beta )})'$, and $A^{(\lambda )} = \bigcap _{\beta < \lambda } A ^{(\beta )}$ for limit ordinals $\lambda$.  We say $A$ is \emph{scattered} if $A^{(\beta )} = \emptyset$ for some ordinal $\beta$, and in that case, for $x \in A$, we let ${\rm rk}_A(x)$ denote the largest ordinal $\beta$ with $x \in A ^{(\beta )}$.  We shall use the following three facts.

\begin{enumerate}

\item[(P1)] Any countable compact Hausdorff space is scattered.

\item[(P2)] If $A \subset B$ are subspaces of a common space, then $A ^{(\beta )} \subset B ^{(\beta )}$ for every $\beta$, hence ${\rm rk}_A (x) \leq {\rm rk}_B(x)$ for all $x \in A$. 

\item[(P3)] Ranks are preserved by homeomorphisms.
\end{enumerate}

\begin{theorem}\label{mexp}
Let $G$ be a locally compact group and $\alpha \in {Aut}(G)$. Then the following are equivalent: 
\begin{enumerate}

    \item $\alpha$ is expansive;
    
    \item $\alpha$ is measure expansive, that is, $E(\alpha)$ contains all nonatomic and nonzero measures; 

    \item $\alpha$ is countably expansive.
\end{enumerate}

\end{theorem}

\begin{proof}
For $(1)\implies (2)$, if $\alpha$ is expansive, then there is a neighborhood $U$ of $e$ such that $\cap \alpha ^n (U) = \{ e \}$.  
Thus, $\nu (\cap \alpha ^n (U)x)=0$ for any $x\in G$ and for any nonatomic measure $\nu$. \\

For $(2) \implies (3)$, suppose $E(\alpha)$ contains all nonatomic and nonzero measures.  As in Theorem 2.1 of \cite{AC}, we can prove that $\alpha$ is countably expansive. \\

For $(3) \implies (1)$, suppose $\alpha$ is countably expansive. Then there exists a neighborhood $U_0$ of $e$ such that $\Gamma _{U_0}$ is countable.  By local compactness, choose a compact neighborhood $U \subset U_0$ of $e$; then $\Gamma _U \subset \Gamma _{U_0}$ is countable.  Let
$$\mathcal S = \{ V \mid V ~~{\rm is~~a~~compact~~neighborhood~~of}~~e, ~~V \subset U \}.$$

Let $V \in \mathcal S$.  Since $\Gamma _V$ is compact and countable, by (P1), $\Gamma _V$ is scattered, so ranks are defined on $\Gamma _V$. Moreover, since $\Gamma _V$ is countable and each nonempty successor stage removes at least one point, all ranks occurring are countable ordinals.  Since $U \in \mathcal S$, the set $\{ {\rm rk}_{\Gamma _V}(e) \mid V \in \mathcal S \}$ is a nonempty set of ordinals and hence has a least element, which is attained.  Define
$$\rho = \min \{ {\rm rk}_{\Gamma _V}(e) \mid V \in \mathcal S \},$$
fix $W \in \mathcal S$ with ${\rm rk}_{\Gamma _W}(e) = \rho$, and set
$$\mathcal F = \{ V \mid V ~~{\rm is~~a~~compact~~neighborhood~~of}~~e, ~~VV^{-1} \subset W \}.$$

Note that $\mathcal F$ closed under finite intersection.  Further for every $V \in \mathcal F$,
$$ {\rm rk}_{\Gamma _V}(e) = \rho.$$

\noindent {\it Claim $1$: for any $V \in \mathcal F$ and any $x \in \Gamma _V$, ${\rm rk}_{\Gamma _V}(x) \leq \rho$.}

\medskip

Let $y \in \Gamma _V$ and $n \in \Z$.  Since $x, y \in \Gamma _V$, we have $\alpha ^n (x) \in V$ and $\alpha ^n (y) \in V$, and since $\alpha ^n$ is an automorphism,
$$\alpha ^n (yx^{-1}) = \alpha ^n (y) \alpha ^n (x)^{-1} \in VV^{-1} \subset W .$$
As $n \in \Z$ was arbitrary, $yx^{-1} \in \Gamma _W$, and as $y \in \Gamma _V$ was arbitrary, $\Gamma _V x^{-1} \subset \Gamma _W$.  Right translation by $x^{-1}$ is a homeomorphism of $\Gamma _V$ onto $\Gamma _V x^{-1}$ carrying $x$ to $e$, so by (P3) and (P2),
$$ {\rm rk}_{\Gamma _V}(x) = {\rm rk}_{\Gamma _V x^{-1}}(e) \leq {\rm rk}_{\Gamma _W}(e) = \rho .$$

\medskip

\noindent {\it Claim $2$: there is $V^* \in \mathcal F$ with $\Gamma _{V^*}^{(\rho )} = \{ e \}$.}

\medskip

Let $V \in \mathcal F$.  By Claim $1$ no point of $\Gamma _V$ has rank exceeding $\rho$, so $\Gamma _V ^{(\rho +1)} = \emptyset$; that is, $\Gamma _V^{(\rho )}$ has no limit points.  Being a closed and discrete subset of the compact set $\Gamma _V$, it is finite, and it contains $e$ because ${\rm rk}_{\Gamma _V}(e) = \rho$.  Fix $V_0 \in \mathcal F$ and write $\Gamma _{V_0}^{(\rho )} = \{ e, b_1, \cdots , b_k \}$.  Since $\mathcal F$ is a neighborhood basis at $e$ and $G$ is Hausdorff, we can chose $V_1$ so that $b_i \notin V_1$ for any $i$, and put $V^* = V_0 \cap V_1$.  Then $V^* \in \mathcal F$, and by (P2), $\Gamma _{V^*}^{(\rho )} \subset \Gamma _{V_0}^{(\rho )}$, while $b_i \notin V^*$ implies $b_i \notin \Gamma _{V^*}$ for each $i$.  Hence $\Gamma _{V^*}^{(\rho )} = \{ e \}$.

\medskip

Now choose a compact neighborhood $V_3 \subset V^*$ of $e$ with $V_3V_3 \subset V^*$.  Then $V_3 \in \mathcal F$, since $V_3V_3^{-1} \subset V^*(V^*)^{-1} \subset W$.

Let $x \in \Gamma _{V_3}$.  For any $y \in \Gamma _{V_3}$ and any $n \in \Z$ we have $\alpha ^n (x) \in V_3$ and $\alpha ^n (y) \in V_3$, so
$$\alpha ^n (xy) = \alpha ^n (x) \alpha ^n (y) \in V_3V_3 \subset V^* ,$$
and hence $x \Gamma _{V_3} \subset \Gamma _{V^*}$.  Left translation by $x$ is a homeomorphism of $\Gamma _{V_3}$ onto $x\Gamma _{V_3}$ carrying $e$ to $x$, so by (P3) and (P2),
$$ {\rm rk}_{\Gamma _{V^*}}(x) \geq {\rm rk}_{x\Gamma _{V_3}}(x) = {\rm rk}_{\Gamma _{V_3}}(e) = \rho.$$
Therefore $x \in \Gamma _{V^*}^{(\rho )} = \{ e \}$, that is, $x = e$. Thus $\Gamma _{V_3} = \{ e \}$ and $\alpha$ is expansive.

\end{proof}

\end{section}

\begin{section}{Compact abelian groups}

\begin{subsection}{Distal automorphisms}

Let $K$ be a compact group and $\alpha$ be an automorphism of $K$.  We say that the pair $(K, \alpha)$ satisfies the descending chain condition if any descending chain $(K_n)$ of $\alpha$-invariant closed subgroups $K_n $ is finite, that
is, there is a $m$ such that $K_n = K_m$ for all 
$n \geq m$.  The descending chain condition plays an important role in $\Z$-actions on compact groups (see \cite{KiSc89}).  For a compact Lie group $K$, any shift-invariant subgroup of $K^\Z$ along with the shift satisfies the descending chain condition, in particular, any automorphism of the torus satisfies the descending chain condition (see Theorem 3.2 of \cite{KiSc89}).  

An automorphism $\alpha$ of a locally compact group $G$ is called distal if $e$ is not in the closure of any orbit $$\{ \alpha ^k (x) \mid k \in \Z \}$$ for $x\in G \setminus \{ e \}$.  Distal automorphisms were introduced by Hilbert and have since been studied extensively; see \cite{RaSh19} and the references therein.

An automorphism $\alpha$ of a compact group $K$ is called unipotent if there is a finite series 
$\{ e \} = K_0 \subset K_1 \subset \cdots \subset K_n = K$ of $\alpha$-invariant closed normal subgroups of $K$ such that $\alpha $ is identity in $K_i/ K_{i-1}$ for all $i\geq 1$.  It can be easily seen that unipotent automorphisms are distal, and any unipotent matrix $A\in GL_n (\Z )$ defines a unipotent automorphism on the $n$-dimensional torus.   

\begin{lemma}\label{ns}
Let $\alpha$ be a distal automorphism of a compact abelian group $K$ such that $(K, \alpha)$ has the descending chain condition.  Then there is $m\geq 1$, and there are small neighborhoods $U$ of $e$ in $K$ such that any orbit contained in $U$ is finite and has at most $ m$ elements.  

In addition, if $\alpha$ is unipotent, then there are small neighborhoods $U$ of $e$ in $K$ such that any orbit contained in $U$ is a fixed point. 
\end{lemma}

\begin{proof}
By Theorem 3.15 of \cite{KiSc89} we get that $K$ is a Lie group.  Then $K$ has finitely 
many connected components, hence the connected component of $K$ is open.  Replacing $K$ by its connected component, we may assume that $K$ is a compact connected Lie group.  Thus, we may assume that $K$ is a torus.  Since $\alpha$ is distal on $K$, there is a series 
$\{ e \} = K_0 \subset K_1 \subset \cdots \subset K_n = K$ of $\alpha$-invariant tori such that $\alpha ^m$ is identity in $K_i/ K_{i-1}$ for all $i\geq 1$.  

% Let $V$ be a neighborhood of $e$ in $K$ such that $VK_i/K_{i-1}$ contains no nontrivial subgroup for all $i\geq 1$ and $U$ be a neighborhood of $e$ such that $UU^{-1}\subset V$.  Let $\beta = \alpha ^m$.  Then $\beta (x) x^{-1} \in K_{n-1}$ for all $x\in K_n$.  
% Let $x \in K$ be such that $\beta ^j(x) \in U$ for all $j$.  Let $y = \beta (x)x^{-1}$.  
% Then $\beta ^j(x) K_{n-2} = y^jx K_{n-2}$.  This implies that $y ^j \in VK_{n-2}$ for all $j$.  Since $VK_i/K_{i-1}$ contains no nontrivial subgroup, we get that $y\in K_{n-2}$, that is 
% $\beta (x) x^{-1}\in K_{n-2}$.  Therefore, by induction, we get that $\beta (x) =x$.  

Let $V$ be a neighborhood of $e$ in $K$ such that $(V\cap K_i)K_{i-1}/K_{i-1}$ contains no nontrivial subgroup of $K_i/K_{i-1}$ for all $i\geq 1$, and let $U$ be a neighborhood of $e$ such that $UU^{-1}\subset V$. Let $\beta=\alpha^m$. Then $\beta(x)x^{-1}\in K_{n-1}$ for all $x\in K_n$. Let $x\in K$ be such that $\beta^j(x)\in U$ for all $j\in\mathbb{Z}$, and let $y=\beta(x)x^{-1}$. Since $y\in K_{n-1}$ and $\beta$ is the identity on $K_{n-1}/K_{n-2}$, we get $\beta^j(x)K_{n-2}=y^jxK_{n-2}$ for all $j\in\mathbb{Z}$. This implies that $y^j\in VK_{n-2}$, and since $y^j\in K_{n-1}$, we get $y^j\in(V\cap K_{n-1})K_{n-2}$ for all $j\in\mathbb{Z}$. Since $(V\cap K_{n-1})K_{n-2}/K_{n-2}$ contains no nontrivial subgroup, we get that $y\in K_{n-2}$, that is, $\beta(x)x^{-1}\in K_{n-2}$. Therefore, by induction, we get that $\beta(x)=x$, that is, $\alpha^m(x)=x$, so the $\alpha$-orbit of $x$ has at most $m$ elements.
\end{proof}

For $\alpha \in {\rm Aut}(G)$ and $C$ be a closed normal $\alpha$-invariant subgroup, let $P ^C_\alpha$ be the pull-back in $G$ of the set of periodic orbits in the quotient group $G/C$ and $F ^C_\alpha$ be the pull-back in $G$ of the set of fixed points in the quotient group $G/C$.  When $C= \{ e \}$, we simply write $P_\alpha$ (resp., $F_\alpha$) instead of $P^{\{e \}} _\alpha$ (resp., $F^{\{e \}} _\alpha$).

\begin{proposition}\label{per}
Let $\alpha$ be a $\nu$-expansive automorphism of a compact group $K$.  Then there is a neighborhood $W$ of $e$ such that for any $\alpha$-invariant closed normal subgroup $C$ of $K$ contained in $W$, $\nu (P^C_\alpha ) =\nu _s(P^C _\alpha ) =\nu ^2 (P ^C _\alpha )=0$.  
In particular, $\nu (P_\alpha )=\nu _s(P _\alpha ) =\nu ^2 (P _\alpha )=0$. 
\end{proposition}

\begin{proof}
Let $\alpha$ be $\nu$-expansive.  Then there is a neighborhood $U$ of $e$ such that for all $x\in K$, $\nu (\Gamma _Ux)=0$ where $\Gamma _U= \bigcap \alpha ^n (U)$.  Let $W$ be a neighborhood of $e$ in $K$ such that $WW^{-1}\subset U$ and $C $ be a $\alpha$-invariant closed normal subgroup of $K$ contained in $W$.

Fix $n \geq 1$ and let $V= \cap _{k=-n}^n\alpha ^k(W)$. Since $F ^C_ {\alpha ^n}$ is a compact subset, there are finitely many $x_1, x_2, \cdots , x_m$ in $F ^C_{\alpha ^n}$ such that $F ^C_{\alpha ^n} \subset \bigcup _{i=1} ^m Vx_i$.  
Let $F_i = F ^C _{\alpha ^n}\cap Vx_i$.  Then $F ^C _{\alpha ^n}=\bigcup F_i$. Since $x_i \in F ^C _{\alpha ^n}$ and $F ^C _{\alpha ^n}$ is a group, $F_i = (F ^C_{\alpha ^n}\cap V )x_i$.  Now for $x\in F^C_{\alpha ^n} \cap V$, we have $x^{-1} \alpha ^n(x) \in C$ and $\alpha ^k(x) \in W $ for all $-n \leq k \leq n$.  This implies that $\alpha ^k (x) \in WC\subset WW^{-1}\subset U$ for any $k \in \Z$.  Therefore, $F_i \subset \Gamma _U x_i$ and hence $\nu (F_i)=0$.  This implies that $\nu (F ^C_{\alpha ^n}) =0$.  Since $P ^C_\alpha = \bigcup _{n\geq 1} F ^C_{\alpha ^n}$, $\nu (P^C_\alpha )=0$.  

By Proposition \ref{con}, $\alpha$ is $\nu *\delta _x$-expansive for any $x\in K$, hence $\nu (P ^C _\alpha x) =0$.   This shows that $\nu _s(P ^C _\alpha )= \int \nu (P ^C_\alpha x) d\nu (x) =0$ and $\nu ^2 (P ^C_\alpha ) = \int \nu (P_\alpha x^{-1}) d\nu (x) =0$.

\end{proof}

\begin{remark}\label{r1}
We now provide an example to show that $\nu ^2(P_\alpha ) =0$ is not sufficient for $\alpha$ to be $\nu$-expansive.  

Let $K= S^1 \times S^1$ and $\alpha (x,y) =(xy, y)$. Then $\alpha$ is distal and $P_\alpha = S^1 \times Q $, where $Q$ is the set of roots of unity.  
Let $\nu = m\times \delta _r$ where $m$ is the Haar measure on $S^1$ and $r$ is not a root of unity.  
Then $\nu ^2 (P_\alpha ) = 0$.  Choose $U = I\times J$ where $I$ and $J$ are small neighborhoods of $1$ in $S^1$.  Then   
$\nu (\Gamma _U (1,r))\geq  m (I)>0$.  This shows that $\alpha$ is not $\nu$-expansive.  
\end{remark}

\begin{theorem}\label{ad}
Let $K$ be a compact abelian group and $\alpha \in {\rm Aut}(K)$ be distal such that $(K, \alpha)$ satisfies the descending chain condition.  Then the following are equivalent:

\begin{enumerate}

\item $\alpha$ is $\nu$-expansive;

\item $\nu _s (P_\alpha ) =0$.  
    
\end{enumerate}  
\end{theorem}

\begin{proof}

\iffalse Using descending chain condition and distality, we get from Theorem 3.15 of \cite{KiSc89} that $K$ is a Lie group.  Then $K$ has finitely many connected components, in particular the connected component of identity in $K$ is open.  So, we may assume that $K$ is a connected.  Since $K$ is a connected Lie group, $K= LM$ where $L=[K, K]$ is a semisimple compact connected Lie group and $M$ is the connected component of the center of $M$.  Thus, both $L$ and $M$ are $\alpha$-invariant.  Since $L$ is semisimple, replacing $\alpha$ by a power of $\alpha$, we may assume that $\alpha$ restricted to $L$ is given by an inner automorphism, say by $g\in L$.  Let $\beta$ be the inner automorphism on $K$ defined by $g$ and $\Gamma$ be the group of inner automorphisms on $K$.  Since $K$ is compact, $\Gamma$ is equicontinuous on $K$ and $\beta \in \Gamma$.  \fi

By Lemma \ref{ns}, there are small neighborhoods $U$ of $e$ in $K$ such that any orbit contained in $U$ is finite and has at most $ m$ elements. 

Let $\Gamma _{U} = \cap \alpha ^n (U)$.  Then $\Gamma _{U} \subset P_\alpha$.  
Suppose $\nu _s (P_\alpha ) =0$.  Then $\nu (P_\alpha x)=0$ for $\nu$-almost every $x$.  Therefore, $\nu (\Gamma _Ux)=0$ for all $\nu$-almost every $x$.  By Lemma 3.1 of \cite{Mor2025}, we see that $\alpha$ is $\nu$-expansive.  This proves that (2) implies (1), and the converse is already shown in Proposition \ref{per}
\end{proof}
\begin{remark}\label{r2}
We now provide examples to show that $\nu _s(P_\alpha ) =0$ is not sufficient for $\alpha$ to be $\nu$-expansive if the pair $(K, \alpha)$ does not satisfy the descending chain condition or $K$ is not abelian.  

Let $K= \Z _p$ be the group of $p$-adic integers.  Then Aut$(K)$ is compact (see Corollary 8.35 of \cite{DM99}).  Let $\mu$ be the normalized Haar measure on $K$ and $\alpha$ be an automorphism of $K$.  Then $\alpha$ is equicontinuous and hence $\alpha$ is not $\mu$-expansive.  If $\mu (P_\alpha ) >0$, then since $P_\alpha$ is a group, $P_\alpha$ is an open subgroup.  Since $K$ is compact, $K/ P_\alpha$ is finite.  Thus, if $\alpha$ is the multiplication of $a\in \Z$ that is prime to $p$, we see that $P_\alpha = \{0 \}$, hence $\mu (P_\alpha ) =0$: here $\mu _s =\mu$.

Let $K$ be any compact connected semisimple Lie group such as $SO(n)$ for $n \geq 3$ and $\mu$ be the normalized Haar measure on $K$.  Let $\alpha$ be an automorphism of $K$.  Then $\alpha$ is equicontinuous and hence $\alpha$ is not $\mu$-expansive.  If $\mu (P_\alpha ) >0$, then since $P_\alpha$ is a group, $P_\alpha$ is an open subgroup.  
Since $K$ is connected, $K= P_\alpha$.  Thus, if $\alpha$ is not periodic, such as an inner automorphism by an irrational rotation, we see that $\mu (P_\alpha ) =0$: here $\mu _s =\mu$.
 
\end{remark}

\begin{remark}
The distality assumption in Theorem \ref{ad} cannot be omitted, even when the automorphism is ergodic with respect to the Haar measure.  Consider an ergodic automorphism $\alpha$ of a torus that is not expansive; for example, consider the automorphism on $\mathbb T^4=\mathbb R^4/\mathbb Z^4$ induced by 

$$A = \begin{pmatrix} 0 & 0 & 0 & -1 \\ 1 & 0 & 0 & 1 \\ 
0 & 1 & 0 & 1 \\ 0 & 0 & 1 & 1 \end{pmatrix} \in GL_4(\Z ).$$ 
\\

Then by Theorem \ref{mexp}, there is a nonatomic probability measure $\nu$ such that $\alpha$ is not $\nu$-expansive.  Since $\alpha$ is ergodic, $P_\alpha $ is countable (see Theorem 2.1 \cite{GoRa17} for a proof), hence $\nu _s (P_\alpha ) =0$.  

More explicitly, take $\alpha$ to be the automorphism of $\mathbb T ^4$ induced by $A$.  Then 
$\mathbb T^4$ contains a vector subgroup $E\simeq \mathbb R^2$ that is $\alpha$-invariant and for $E$ equipped with the Euclidean norm, all $\alpha$-orbits on $E$ are bounded.  Let $\nu$ be any nonatomic probability measure in $E$.  Since $E\hookrightarrow \mathbb T^4$ is continuous, for any open set $U$ in $\mathbb T ^4$, $\Gamma _U$ contains an open subset of $E$.  This shows that $\alpha$ is not $\nu$-expansive.  

\end{remark}

However, in the case of general compact abelian groups, the following holds: 

\begin{theorem}
Let $K$ be a compact abelian group and $\alpha \in {\rm Aut}(K)$ be distal.  Then the following are equivalent:

\begin{enumerate}

\item $\alpha$ is $\nu$-expansive;

\item there is a neighborhood $U$ of $e$ such that $\nu _s (P ^C_\alpha ) =0$ for all $\alpha$-invariant compact subgroups $C$ of $K$ contained in $U$.  
    
\end{enumerate}  
\end{theorem}

\begin{proof}
Assume that there is a neighborhood $U$ of $e$ such that $\nu _s (P ^C_\alpha ) =0$ for all $\alpha$-invariant compact subgroups $C$ of $K$ contained in $U$.  By Theorem 3.16 of \cite{KiSc89}, $U$ contains a $\alpha$-invariant compact (normal) subgroup $D$ of $K$ such that $(K/D, \overline {\alpha })$ satisfies the descending chain condition where $\overline{\alpha }$ is the factor automorphism on $K/D$ corresponding to $\alpha$. By assumption $\nu ^*_s(P_{\overline{\alpha }})=0$ where $\nu ^*$ is the push-forward of $\nu$ in $K/D$.  Therefore, Theorem \ref{ad} implies that $\overline{\alpha }$ is $\nu ^*$-expansive.  Now the result follows from Proposition \ref{q}.
\end{proof}

\end{subsection}

\subsection{Ergodicity and measure expansivity}

\begin{theorem}\label{serg}
Let $K$ be a compact group with a non-atomic probability measure $\nu$. 
If $\alpha \in \mathrm{Aut}(K)$ is ergodic with respect to $\nu_s = \nu * \check{\nu}$, 
then $\alpha$ is $\nu$-expansive.
\end{theorem}

\begin{proof}
Let $U$ be an open neighborhood of $e$ in $K$ and let 
$\Gamma_U^{\alpha} = \bigcap_{n \in \mathbb{Z}} \alpha^n(U)$.
Since $\Gamma_U^{\alpha}$ is $\alpha$-invariant and $\alpha$ is ergodic 
with respect to $\nu_s$:
$$\nu_s(\Gamma_U^{\alpha}) = 0 \quad \text{or} \quad 
\nu_s(K \setminus \Gamma_U^{\alpha}) = 0$$

We claim that the second case cannot hold for all $U$. 
Taking a decreasing sequence $U_k \downarrow \{e\}$, we have 
$\Gamma_{U_k}^{\alpha} \downarrow \{e\}$ and by continuity of measure from above:
$$\nu_s(\Gamma_{U_k}^{\alpha}) \to \nu_s(\{e\})=0$$

Since $\nu_s(\Gamma_{U_k}^{\alpha}) \in \{0, 1\}$ by ergodicity, 
there exists $k_0$ such that:
$\nu_s(\Gamma_{U_{k_0}}^{\alpha})= 0$ and hence we have $\int_K \nu(\Gamma_{U_{k_0}}^{\alpha}  x) \, d\nu(x) = 0$. Therefore, $\nu(\Gamma_{U_{k_0}}^{\alpha}\cdot x) = 0$ for $\nu$-almost every $x \in K$, and thus by \cite[Lemma 3.1]{Mor2025},  $\alpha$ is $\nu$-expansive.
\end{proof}

\begin{corollary}
Let $K$ be a compact group with a non-atomic probability measure $\nu$. 
If $\alpha \in \mathrm{Aut}(K)$ is weak mixing with respect to $\nu$, 
then $\alpha$ is $\nu$-expansive.   
\end{corollary}

\begin{proof}
Let $\phi \colon K \times K \to K$ be the map given by $\phi (x,y) =x y^{-1}$ for all $x,y \in K$.  Then $\phi (\alpha (x), \alpha (y)) = \alpha (\phi (x,y))$.  If $\alpha$ is weak mixing with respect to $\nu$, then $\alpha \times \alpha$ is ergodic on $K\times K$ with respect to $\nu \times \nu$.  Therefore, $\alpha$ is ergodic with respect to $\nu _s$, hence Theorem \ref{serg} implies that $\alpha$ is $\nu$-expansive.  
\end{proof}

\begin{remark}
Ergodicity with respect to measure $\nu$ need not ensure $\alpha$ is $\nu$-expansive. Recall the example in Remark \ref{r1}: $K= S^1 \times S^1$, $\alpha \colon K \to K$ is $\alpha (x,y) =(xy, y)$ and $\nu = m\times \delta _r$ where $m$ is the Haar measure on $S^1$ and $r$ is not a root of unity.  By Remark \ref{r1}, $\alpha$ is not $\nu$-expansive.  Further, it may be noted that $\nu$ is $\alpha$-invariant, and we now show that $\alpha$ is ergodic with respect to $\nu$.  Let $A\subset S^1\times S^1$ be any $\alpha$-invariant set with $\nu (A) >0$.  Take $S = S^1 \times r$.   Then $A \cap S = B\times r$ for some measurable $B \subset S^1$.  Since $A$ and $S$ are $\alpha$-invariant, $B$ is a subset of $S^1$ that is invariant under rotation by $r$.    Since $\nu (A) >0$, $m(B)>0$.  Since $r$ is not a root of unity, $m (B)=1$, hence $\nu (A)=1$. Thus, ergodicity need not ensure the measure expansivity of $\alpha$.
\end{remark}

\end{section}

\end{sloppypar}
\end{document}